\documentclass[11pt]{amsart}

\usepackage[T1]{fontenc}
\usepackage[utf8]{inputenc}
\usepackage{amsmath,amssymb,amsthm}
\usepackage[margin=2.8cm]{geometry}
\usepackage{booktabs}
\usepackage[colorlinks,linkcolor=red!60!black,citecolor=green!40!black,urlcolor=blue!60!black]{hyperref}
\usepackage{xcolor}

\newtheorem{theorem}{Theorem}
\newtheorem{lemma}[theorem]{Lemma}
\newtheorem{proposition}[theorem]{Proposition}
\newtheorem{corollary}[theorem]{Corollary}
\newtheorem{fact}[theorem]{Fact}
\theoremstyle{definition}
\newtheorem{definition}[theorem]{Definition}
\newtheorem{problem}[theorem]{Problem}
\theoremstyle{remark}
\newtheorem{remark}[theorem]{Remark}

\newcommand{\vH}{\vec{H}}
\newcommand{\vE}{\vec{E}}
\newcommand{\ve}{\vec{e}}
\newcommand{\first}{\operatorname{first}}
\newcommand{\last}{\operatorname{last}}

\begin{document}

\title[Minimum number of edges in 3-digraphs with Property O]{The minimum number of edges in \texorpdfstring{$3$}{3}-digraphs\texorpdfstring{\\}{ } with Property~O}

\author{R. P. Barbosa}
\address{Instituto de Matem\'atica, Estat\'istica e Ci\^encia da Computa\c{c}\~ao,
Universidade de S\~ao Paulo, 05508-090 S\~ao Paulo, Brazil}
\email{regis.prado@ime.usp.br}

\date{\today}


\begin{abstract}
A directed $k$-uniform hypergraph, or $k$-digraph, has \emph{Property~O} if for every
linear order of its vertex set some directed edge is consistent with the order.
Duffus, Kay and R\"odl asked for the minimum number $f(k)$ of edges in a $k$-digraph
with Property~O. It is known that $7\le f(3)\le 10$. We prove that $f(3)=10$.
The lower bound combines a structural result, stating that every critical
$k$-digraph with $k\ge 3$ has at least $|V|+2$ edges, with an exhaustive
computer search. As a consequence, for $k=3$ there is a $k$-digraph with Property~O
that simultaneously has the minimum number of vertices and the minimum number of
edges, which answers a question of Kronenberg, Kusch, Lamaison, Micek and Tran for
$k=3$.
\end{abstract}

\maketitle

% ==================================================================
\section{Introduction}
% ==================================================================

Duffus, Kay and R\"odl~\cite{DKR} asked how few edges a uniform hypergraph can have
if its edges are directed in such a way that every linear order of the vertices agrees
with the direction of some edge. We first set some terminology.

A \emph{$k$-digraph} $\vH=(V,\vE)$ is obtained from a $k$-graph by giving each edge a
direction, that is, each \emph{diedge} $\ve\in\vE$ is an ordered $k$-tuple
$(v_1,\dots,v_k)$ of distinct vertices (distinct diedges have distinct underlying
sets). Given a linear order $<$ on $V$, we say that
$\ve=(v_1,\dots,v_k)$ is \emph{consistent} with $<$ if $v_1<\dots<v_k$.

\begin{definition}[Property O; Duffus, Kay and R\"odl~\cite{DKR}]
A $k$-digraph $\vH=(V,\vE)$ has \emph{Property~O} if, for every linear order $<$ on $V$,
there is a diedge $\ve\in\vE$ that is consistent with $<$. Let $f(k)$ be the minimum
number of diedges in a $k$-digraph with Property~O.
\end{definition}

Since each diedge is consistent with exactly a $1/k!$ fraction of the linear orders,
$f(k)\ge k!$. Duffus, Kay and R\"odl~\cite{DKR} proved $f(k)\le (k^2\ln k)\,k!$ for
large $k$ and asked whether $f(k)/k!\to\infty$. Kronenberg, Kusch, Lamaison, Micek and
Tran~\cite{KKLMT} showed that
\[
  k!+1\ \le\ f(k)\ \le\ \Bigl(\Bigl\lfloor \tfrac k2\Bigr\rfloor+1\Bigr)k!
  -\Bigl\lfloor \tfrac k2\Bigr\rfloor (k-1)!
  \qquad (k\ge 3).
\]
For $k=2$ one easily has $f(2)=3$, and for $k=3$ the bounds above give
$7\le f(3)\le 10$. Property~O has also been studied for linear hypergraphs by Jiang,
Lamaison and Ouyang~\cite{JLO}. Our main result closes the gap for $k=3$.

\begin{theorem}\label{thm:main}
$f(3)=10$.
\end{theorem}

The upper bound is given by the construction of~\cite{KKLMT} (see
Section~\ref{sec:upper}). For the lower bound we study \emph{critical} $k$-digraphs,
that is, $k$-digraphs with Property~O such that no proper subdigraph has
Property~O (see Section~\ref{sec:prelim}). Our structural result is the following.

\begin{theorem}\label{thm:structure}
Let $k\ge 3$ and let $\vH=(V,\vE)$ be a critical $k$-digraph. Then
$|\vE|\ge |V|+2$.
\end{theorem}

Theorem~\ref{thm:structure} shows that a hypothetical $3$-digraph with Property~O and
at most $9$ diedges would contain a critical one on at most $7$ vertices, and we rule
this out by an exhaustive computer search, verified by independent programs.
Combined with an example of~\cite{KKLMT}, Theorem~\ref{thm:main} also answers a question
of~\cite{KKLMT} for $k=3$ (see Section~\ref{sec:remarks}).

\subsection*{Outline of the paper}
In Section~\ref{sec:prelim} we fix notation and introduce an auxiliary digraph.
Section~\ref{sec:structure} contains the proof of Theorem~\ref{thm:structure}.
In Section~\ref{sec:upper} we present the construction showing $f(3)\le 10$, and in
Section~\ref{sec:lower} we prove $f(3)\ge 10$. We close with some remarks in
Section~\ref{sec:remarks}.

% ==================================================================
\section{Preliminaries and notation}\label{sec:prelim}
% ==================================================================

For a positive integer $n$ we write $[n]=\{1,2,\dots,n\}$. For a diedge
$\ve=(v_1,\dots,v_k)$ we write $\first(\ve)=v_1$ and $\last(\ve)=v_k$.
A \emph{subdigraph} of $\vH=(V,\vE)$ is a $k$-digraph $(V',\vE')$ with
$V'\subseteq V$ and $\vE'\subseteq\vE$, where every diedge of $\vE'$ has all its
vertices in $V'$; it is \emph{proper} if
$|V'|+|\vE'|<|V|+|\vE|$.

\begin{definition}
A $k$-digraph $\vH$ is \emph{critical} if it has Property~O and no proper subdigraph
of $\vH$ has Property~O.
\end{definition}

Every $k$-digraph with Property~O contains a critical subdigraph: among its
subdigraphs with Property~O, take one minimising $|V|+|\vE|$. Since deleting an
isolated vertex does not affect Property~O, a critical $k$-digraph has no isolated
vertices; and, for every $\ve\in\vE$, the $k$-digraph $(V,\vE\setminus\{\ve\})$ does
not have Property~O.

\begin{definition}[Auxiliary digraph]
Given a $k$-digraph $\vH=(V,\vE)$, let $G=G(\vH)$ be the directed multigraph on $V$
having, for each $\ve\in\vE$, one arc from $\first(\ve)$ to $\last(\ve)$. We write
$d^+(v)$ and $d^-(v)$ for the out- and in-degree of $v$ in $G$.
\end{definition}

Note that $G$ has no loops, $\sum_v d^+(v)=\sum_v d^-(v)=|\vE|$, and $d^+(v)$ (resp.\
$d^-(v)$) is the number of diedges whose first (resp.\ last) vertex is $v$.

The key observation is that, for $k\ge3$, a diedge whose first and last vertices are
adjacent in the order cannot be consistent with it, since its $k-2\ge1$ middle vertices
would have to lie strictly between them.

\begin{definition}
A linear order $<$ on $V$ is \emph{blocking} for $\vH$ if every arc $(a,b)$ of
$G(\vH)$ is either \emph{backward} ($b<a$) or \emph{short} ($a<b$ and $a,b$ are
consecutive in $<$).
\end{definition}

\begin{fact}\label{fact:blocking}
Let $k\ge3$. If a $k$-digraph $\vH$ admits a blocking order, then $\vH$ does not have
Property~O.
\end{fact}

\begin{proof}
Let $<$ be a blocking order and $\ve\in\vE$. The arc $(\first(\ve),\last(\ve))$ of
$G(\vH)$ is backward or short. In the first case $\ve$ is clearly not consistent
with~$<$; in the second, the $k-2\ge1$ middle vertices of $\ve$ cannot lie strictly
between $\first(\ve)$ and $\last(\ve)$.
\end{proof}

% ==================================================================
\section{Critical \texorpdfstring{$k$}{k}-digraphs}\label{sec:structure}
% ==================================================================

\begin{lemma}\label{lem:firstlast}
Let $\vH=(V,\vE)$ be a critical $k$-digraph. Then every
$v\in V$ is the last vertex of some diedge and the first vertex of some diedge, that is,
$d^+(v)\ge1$ and $d^-(v)\ge1$.
\end{lemma}

\begin{proof}
Let $v\in V$. Since $\vH$ has no isolated vertices, some $\vec g\in\vE$ contains $v$. If $\last(\vec g)=v$ we are done, so
assume not. Since $\vH$ is critical, $(V,\vE\setminus\{\vec g\})$ does not have
Property~O, so there is a linear order $<$ such that $\vec g$ is the only diedge
consistent with $<$. Let $<'$ be obtained from $<$ by moving $v$ to the last position.
As $\vH$ has Property~O, some $\ve\in\vE$ is consistent with $<'$. We have
$\ve\neq\vec g$, since $v$ is last in $<'$ but not last in $\vec g$. If $v\notin\ve$,
then $\ve$ would also be consistent with $<$, because $<$ and $<'$ agree on
$V\setminus\{v\}$; this contradicts the choice of $<$. Hence $v\in\ve$, and since $v$
is the largest vertex in $<'$, $v=\last(\ve)$. The statement for first vertices follows
in the same way by moving $v$ to the first position.
\end{proof}

\begin{corollary}\label{cor:E>=V}
Every critical $k$-digraph satisfies $|\vE|\ge|V|$.
\end{corollary}

\begin{proof}
$|\vE|=\sum_v d^-(v)\ge |V|$ by Lemma~\ref{lem:firstlast}.
\end{proof}

\begin{lemma}\label{lem:V+1}
Let $k\ge3$ and let $\vH=(V,\vE)$ be a critical $k$-digraph. Then
$|\vE|\ge|V|+1$.
\end{lemma}

\begin{proof}
Suppose $|\vE|=|V|$. By Lemma~\ref{lem:firstlast}, $d^+(v)=d^-(v)=1$ for every
$v\in V$, so $G=G(\vH)$ is a vertex-disjoint union of directed cycles
$C_1,\dots,C_r$, each of length at least~$2$. Write $C_i=(c^i_1,\dots,c^i_{\ell_i})$
and consider the order
$c^1_1<\dots<c^1_{\ell_1}<c^2_1<\dots<c^2_{\ell_2}<\dots<c^r_{\ell_r}$.
Every arc $(c^i_j,c^i_{j+1})$ is short and every arc $(c^i_{\ell_i},c^i_1)$ is
backward. This order is blocking, contradicting Fact~\ref{fact:blocking}.
\end{proof}

\begin{proof}[Proof of Theorem~\ref{thm:structure}]
By Lemma~\ref{lem:V+1} it suffices to rule out $|\vE|=|V|+1$. In that case,
Lemma~\ref{lem:firstlast} implies that there is exactly one vertex $v$ with $d^+(v)=2$
and exactly one vertex $u$ with $d^-(u)=2$; all other degrees are $1$. Let $y$ be an
out-neighbour of $v$ in $G$, chosen as $y=u$ if $u$ is an out-neighbour of $v$, and let
$G_0$ be obtained from $G$ by deleting one arc from $v$ to $y$. In $G_0$ every vertex
has out-degree~$1$. We construct a blocking order of $G$ in which $y$ is the smallest
vertex. Then the deleted arc $(v,y)$ is backward (recall $v\neq y$), so it suffices to
make every arc of $G_0$ backward or short.

\emph{Case 1: $y=u$.} Then every vertex has in-degree $1$ in $G_0$, so $G_0$ is a
disjoint union of directed cycles. Order the cycles as in the proof of
Lemma~\ref{lem:V+1}, starting with the cycle containing $y$, listed from $y$.

\emph{Case 2: $y\neq u$.} In $G_0$ the vertex $y$ has in-degree $0$, the vertex $u$ has
in-degree $2$ and all other vertices have in-degree~$1$. Follow out-arcs from $y$:
$y=p_1\to p_2\to\cdots$ until the first repetition $p_{m+1}=p_j$. Since $y$ has
in-degree $0$, we have $j\ge2$, so $p_j$ receives arcs from both $p_{j-1}$ and $p_m$,
and therefore $p_j=u$. All in-arcs of $p_1,\dots,p_m$ come from
$\{p_1,\dots,p_m\}$, so on the remaining vertices every in- and out-degree in $G_0$
is $1$, and they span a disjoint union of directed cycles. Consider the order starting
with $p_1<\dots<p_m$ followed by the remaining cycles as in the proof of
Lemma~\ref{lem:V+1}. The arcs $(p_i,p_{i+1})$ are short and $(p_m,p_j)$ is backward.

In both cases we obtain a blocking order, which contradicts Fact~\ref{fact:blocking}.
\end{proof}

% ==================================================================
\section{The upper bound}\label{sec:upper}
% ==================================================================

The following $3$-digraph is a variant of the $8$-vertex construction
of~\cite{KKLMT}, in which two of the auxiliary vertices are identified.
(In~\cite{KKLMT}, two pairs of auxiliary vertices are identified to obtain a
$3$-digraph with $6$ vertices and $10$ diedges with Property~O.)

\begin{proposition}\label{prop:upper}
The $3$-digraph on $V=\{1,\dots,7\}$ with diedges
\[
\begin{array}{lllll}
(1,2,3), & (1,3,5), & (5,3,2), & (6,1,2), & (3,1,6),\\
(2,1,4), & (2,4,5), & (5,4,1), & (4,2,7), & (7,2,1)
\end{array}
\]
has Property~O. In particular $f(3)\le10$.
\end{proposition}

\begin{proof}
Let $<$ be a linear order on $V$. Suppose first that $1<2$. If $2<3$, then $(1,2,3)$ is
consistent with $<$. If $1<3<2$, then $(1,3,5)$ is consistent if $3<5$ and $(5,3,2)$ if
$5<3$. If $3<1<2$, then $(3,1,6)$ is consistent if $1<6$ and $(6,1,2)$ if $6<1$.
The case $2<1$ is symmetric, with $(2,1,4)$, $(2,4,5)$, $(5,4,1)$, $(4,2,7)$, $(7,2,1)$
in place of $(1,2,3)$, $(1,3,5)$, $(5,3,2)$, $(3,1,6)$, $(6,1,2)$.
\end{proof}

\begin{remark}
A computer check confirms that this $3$-digraph is critical: removing any of its ten
diedges destroys Property~O.
\end{remark}

\begin{remark}\label{rem:tight}
If the auxiliary vertices are not reused, that is, if the vertex $5$ in the diedges
$(2,4,5)$ and $(5,4,1)$ is replaced by a new vertex $8$, we obtain the original
construction of~\cite{KKLMT}, with $8$ vertices and $10$ diedges. The proof of
Proposition~\ref{prop:upper} applies verbatim, and a computer check shows that this
$3$-digraph is also critical. Hence $|\vE|=|V|+2$ is attained, and
Theorem~\ref{thm:structure} is best possible for $k=3$.
\end{remark}

% ==================================================================
\section{The lower bound}\label{sec:lower}
% ==================================================================

\subsection{Reduction to a finite problem}

\begin{lemma}\label{lem:cases}
Let $\vH$ be a $3$-digraph containing two diedges with the same first vertex. Then,
after relabelling the vertices, $\vH$ contains $(1,2,3)$ and one of
\[
(1,2,4),\qquad (1,4,2),\qquad (1,4,3),\qquad (1,4,5).
\]
\end{lemma}

\begin{proof}
Relabel so that the first diedge is $(1,2,3)$; the second is $(1,a,b)$ with
$\{a,b\}\neq\{2,3\}$. Relabelling the vertices outside $\{1,2,3\}$, the possibilities
are $(1,2,4)$, $(1,3,4)$, $(1,4,2)$, $(1,4,3)$ and $(1,4,5)$. Exchanging the roles of
the two diedges and applying $3\mapsto2$, $4\mapsto3$, $2\mapsto4$ transforms the pair
$\{(1,2,3),(1,3,4)\}$ into $\{(1,4,2),(1,2,3)\}$, so the case $(1,3,4)$ reduces to
$(1,4,2)$.
\end{proof}

\begin{proposition}[Computer-assisted]\label{prop:computer}
There is no critical $3$-digraph $\vH=(V,\vE)$ with $V\subseteq[7]$ and $|\vE|\le 9$
that contains $(1,2,3)$ and one of the four diedges listed in Lemma~\ref{lem:cases}.
\end{proposition}

\begin{proof}[Proof of $f(3)\ge10$, assuming Proposition~\ref{prop:computer}]
Suppose some $3$-digraph with Property~O has at most $9$ diedges. It contains a
critical subdigraph $\vH=(V,\vE)$ with $|\vE|\le9$. By Theorem~\ref{thm:structure},
$|V|\le|\vE|-2\le7$. Moreover $|\vE|>|V|$, so by the pigeonhole principle two diedges
have the same first vertex. By Lemma~\ref{lem:cases}, after relabelling the vertices
with elements of $[7]$, $\vH$ contradicts Proposition~\ref{prop:computer}.
\end{proof}

\subsection{The search}

We regard Property~O as a covering problem: each triple $(a,b,c)$ \emph{covers} the
$7!/6=840$ permutations of $[7]$ with which it is consistent. A $3$-digraph
$(V,\vE)$ with $V\subseteq[7]$ has Property~O if and only if $\vE$ covers all
$7!=5040$ permutations of $[7]$, since every linear order of $V$ extends to one of
$[7]$ and every permutation of $[7]$ restricts to one of $V$.

The program enumerates the $5040$ permutations and runs a depth-first search that
maintains a set $\vE$ of diedges, starting from $(1,2,3)$ and one of the four diedges
of Lemma~\ref{lem:cases}. At each step it finds the first permutation $\sigma$ (in a
fixed order) that is not covered by $\vE$. Any $3$-digraph with Property~O containing
$\vE$ must contain one of the $\binom{7}{3}=35$ triples consistent with $\sigma$, so
the search branches over these triples, skipping those whose underlying set already
appears in $\vE$. In addition:
\begin{enumerate}
\item \emph{Symmetry between branches.} After the branch that adds a triple $t$ has
been explored, $t$ is forbidden in the remaining branches of the same node and in all
their descendants, since every solution containing $t$ has already been considered.
\item \emph{Degree bound.} For the current set $\vE$, let
$b^+(\vE)=\sum_{w}\max\{1,d^+_{\vE}(w)\}$ and $b^-(\vE)=\sum_{w}\max\{1,d^-_{\vE}(w)\}$,
where the sums run over the vertices $w$ contained in some diedge of $\vE$.
Nodes with $b^+(\vE)>9$ or $b^-(\vE)>9$ are discarded.
\end{enumerate}
The search stops and reports an example as soon as $\vE$ covers all permutations.

\begin{lemma}[Completeness]\label{lem:complete}
If there is a critical $3$-digraph $\vH^*=(V^*,\vE^*)$ as in
Proposition~\ref{prop:computer}, then the search reports an example.
\end{lemma}

Because of the pruning rules above, the search does not try every ordering of the
diedges of a solution; the proof shows that one particular ordering of the diedges
of $\vH^*$ survives all of them. At each step this ordering adds the first diedge of
$\vH^*$, in the order in which candidates are tried, that covers the first uncovered
permutation.

\begin{proof}
Start the search from the two diedges of Lemma~\ref{lem:cases} contained in $\vH^*$.
Call a node \emph{good} if its current set $\vE$ satisfies
\begin{enumerate}
\item[(a)] $\vE\subseteq\vE^*$, and
\item[(b)] no diedge of $\vE^*\setminus\vE$ is forbidden at this node.
\end{enumerate}
The root is good. We show that every good node either reports an example or has a
good child that is explored, with one more diedge. Consider a good node. If $\vE$ covers all
permutations, an example is reported. Otherwise, let $\sigma$ be the first uncovered
permutation. Since $\vH^*$ has Property~O, some $t\in\vE^*\setminus\vE$ is consistent
with $\sigma$; choose the first such $t$ in the order in which the candidates are
tried. The node is not discarded: by
Lemma~\ref{lem:firstlast}, every vertex of $\vH^*$ is the first vertex of some diedge of
$\vE^*$, so
$b^+(\vE)\le\sum_{w\in V^*}d^+_{\vE^*}(w)=|\vE^*|\le9$, and similarly $b^-(\vE)\le9$.
The candidate $t$ is tried: its underlying set is not used by $\vE$, because
$\vE\cup\{t\}\subseteq\vE^*$ and distinct diedges have distinct underlying sets, and it
is not forbidden, by~(b). Moreover, the only triples that become forbidden at this node
are its candidates, that is, triples consistent with~$\sigma$, each one only after its
own branch has been explored. Those explored before~$t$ precede~$t$ in the order in
which candidates are tried and are not in~$\vE$, so, by the choice of~$t$, none of them
is in~$\vE^*$. Hence no diedge of $\vE^*\setminus(\vE\cup\{t\})$ is forbidden at the
child $\vE\cup\{t\}$, and this child is good. Following good children from the root,
the search reaches the node with $\vE=\vE^*$ after at most $|\vE^*|$ steps, and this node
covers all permutations. The search may stop earlier, if it finds another example
before reaching this node. In either case an example is reported.
\end{proof}

\subsection{Results and verification}

Table~\ref{tab:results} summarises the computations. To guard against programming
errors, the same search was run with the bound $9$ replaced by $10$, in which case the
program finds a $3$-digraph with Property~O, as it must by
Proposition~\ref{prop:upper}. The example found by Program~A in this control run is
\[
\begin{array}{lllll}
(1,2,3), & (1,2,4), & (3,4,2), & (4,3,5), & (4,5,6),\\
(5,3,2), & (2,6,5), & (2,5,4), & (5,2,1), & (6,2,1),
\end{array}
\]
which is critical and has only $6$ vertices.

\begin{table}[ht]
\centering
\begin{tabular}{lccc}
\toprule
Program & bound & result & time \\
\midrule
Program A                & $\le 9$  & no example    & $175$\,s \\
Program A (control)      & $\le 10$ & example found & $1080$\,s \\
Program B                & $\le 9$  & no example    & $196$\,s \\
Program B (control)      & $\le 10$ & example found & $1.4$\,s \\
\bottomrule
\end{tabular}
\caption{Computations. Programs compiled with GCC, option \texttt{-O2},
on a laptop with an Intel Core i7-11390H processor (3.40\,GHz) and 8\,GB of RAM,
running Windows.}
\label{tab:results}
\end{table}

Program~B is an independent implementation, generated by an AI model (Claude, by
Anthropic) and run by the author, who did not review its code in detail. Its role is
that of an independent cross-check: it agrees with Program~A, it passes the control
run, and the example it finds in that run was verified to have Property~O. It does not use
Lemmas~\ref{lem:firstlast} and~\ref{lem:cases}: it starts only from $(1,2,3)$, at each
node it branches on the uncovered permutation with the fewest admissible candidates, and
it discards a node if the remaining diedges cannot cover all uncovered permutations
even if each of them covered as many new permutations as possible. In particular,
Program~B shows the stronger statement that no $3$-digraph with Property~O on at most
$7$ vertices has at most $9$ diedges, which, together with
Theorem~\ref{thm:structure}, gives $f(3)\ge10$ independently of
Lemmas~\ref{lem:firstlast} and~\ref{lem:cases} and of the pruning rules of Program~A.

\subsection*{Code availability}
The source code of Programs~A and~B is available at
\url{https://github.com/Regispb/property-o-f3}.

% ==================================================================
\section{Concluding remarks}\label{sec:remarks}
% ==================================================================

Kronenberg, Kusch, Lamaison, Micek and Tran~\cite{KKLMT} showed that the minimum number
$n(3)$ of vertices of a $3$-digraph with Property~O is $6$, and exhibited a $3$-digraph
with $6$ vertices and $10$ diedges with Property~O. They asked whether, for $k\ge3$,
there is a $k$-digraph with Property~O having simultaneously $n(k)$ vertices and $f(k)$
diedges. Together with Theorem~\ref{thm:main}, their example answers this question
positively for $k=3$; the example found by Program~A in Section~\ref{sec:lower} is
another one.

It would be interesting to determine $f(4)$. Theorem~\ref{thm:structure} holds for
every $k\ge3$, but the search space grows quickly with~$k$. By
Remark~\ref{rem:tight}, Theorem~\ref{thm:structure} is best possible for $k=3$; we do
not know whether the same holds for $k\ge4$.

\begin{problem}[Duffus, Kay and R\"odl~\cite{DKR}]
Is it true that $f(k)/k!\to\infty$ as $k\to\infty$?
\end{problem}

\section*{Acknowledgements}

The author thanks Yoshiharu Kohayakawa for suggesting the problem and for many helpful
discussions, and Meysam Miralaei for helpful discussions.

Parts of the text of this paper were written with the assistance of an AI model
(Claude, by Anthropic), which was also used to generate Program~B
(Section~\ref{sec:lower}). The author has checked the text and the mathematical
arguments and takes full responsibility for the content of the paper.

% ==================================================================

\end{document}